\documentclass[11pt]{article}
\usepackage[letterpaper,hmargin=.88in,top=.83in,bottom=.83in]{geometry}
\usepackage[T1]{fontenc}

\usepackage{lmodern,amsmath,amssymb,amsthm,mathtools,microtype}
\usepackage{booktabs,tikz,caption,titlesec,needspace}
\usepackage[hidelinks,pdftitle={Three-coordinate marginals of random subtree lengths determine the tree},
  pdfauthor={Fangyuan Lin}]{hyperref}
\usepackage{cleveref}
\titleformat{\section}{\large\bfseries}{\thesection.}{.55em}{}
\titleformat{\subsection}{\normalsize\bfseries}{\thesubsection.}{.5em}{}
\titlespacing*{\section}{0pt}{2.5ex plus .5ex minus .4ex}{1.1ex}
\titlespacing*{\subsection}{0pt}{2ex plus .5ex minus .3ex}{.7ex}
\newtheorem{theorem}{Theorem}[section]
\newtheorem{lemma}[theorem]{Lemma}
\newtheorem{corollary}[theorem]{Corollary}
\newtheorem{proposition}[theorem]{Proposition}
\newcommand{\D}{\mathcal D}
\newcommand{\E}{\mathbb E}
\newcommand{\lead}[1]{\par\smallskip\noindent\textbf{#1}\enspace}
\newcommand{\doi}[1]{\href{https://doi.org/#1}{\nolinkurl{doi:#1}}}

\begin{document}
\setlength{\abovedisplayskip}{7pt plus 2pt minus 2pt}
\setlength{\belowdisplayskip}{7pt plus 2pt minus 2pt}
\setlength{\belowdisplayshortskip}{5pt plus 1pt minus 1pt}
\begin{center}
{\LARGE Reconstructing Trees from Three-Dimensional Marginals \\of Random Subtree Lengths\par}
\vspace{9pt}
{\large Fangyuan Lin}\\[4pt]
{\small Department of Statistics, Columbia University\quad \href{mailto:fl2744@columbia.edu}{\texttt{fl2744@columbia.edu}}}
\end{center}

\begin{abstract}
Let $T$ be a tree with $n$ leaves. Sample its leaves uniformly without replacement, and let $W_k$ be the length of the subtree spanned by the first $k$ leaves. In 2018, Evans and Lanoue asked whether the joint distribution of $(W_2,\ldots,W_n)$ determines $T$ up to isomorphism and established this for several classes of trees. In this paper, we resolve the question in full generality. In fact, it suffices to know the joint distribution of $(W_i,W_j,W_k)$ for every $2\leq i\leq j\leq k\leq n$. Our proof rests on the observation that when the leaves are partitioned into two groups, the subtrees they span either intersect or are connected by a single edge. Using the inclusion--exclusion principle, we recover the average distance between these subtrees and thereby determine how evenly a single edge can divide the leaves. We then reconstruct the tree from its most balanced divisions.
\end{abstract}

\section{Introduction}

\begin{figure}[!ht]
\centering
\begin{tikzpicture}[line cap=round,line join=round]
\definecolor{spanblue}{RGB}{14,82,135}
\foreach \k/\offset/\length in {2/0/4,3/5.35/7,4/10.70/8}{
\begin{scope}[xshift=\offset cm]
\draw[black!42,line width=.6pt] (0,0)--(3.52,0);
\foreach \x/\angles in {0/{132,228},.88/{62,118,270},1.76/{90,270},2.64/{51,90,129,245,295},3.52/{-62,0,62}}{
 \foreach \a in \angles {
  \draw[black!42,line width=.6pt] (\x,0)--++(\a:.57) node[fill=black!50,circle,inner sep=1.1pt]{};
 }
}
\draw[spanblue,line width=1.45pt] (132:.57)--(0,0)--(1.76,0)--(1.76,.57);
\ifnum\k>2 \draw[spanblue,line width=1.45pt] (1.76,0)--(3.52,0)--++(-62:.57);\fi
\ifnum\k>3 \draw[spanblue,line width=1.45pt] (.88,0)--(.88,-.57);\fi
\foreach \x in {0,.88,1.76,2.64,3.52}{\fill[black!75] (\x,0) circle (1.45pt);}
\foreach \m/\x/\a/\pos in {1/0/132/above,2/1.76/90/above,3/3.52/-62/below,4/.88/270/below}{
 \ifnum\m>\k\else
 \path (\x,0)++(\a:.57) node[fill=spanblue,circle,inner sep=2pt]{} node[\pos,spanblue,font=\small\bfseries,inner sep=3pt]{\m};
 \fi
}
\node at (1.76,-1.23) {$W_{\k}=\length$};
\end{scope}}
\end{tikzpicture}
\caption{The first four draws on a tree with unit edge lengths. The numbers indicate the order of the draws. The first two leaves span four edges. The third adds three edges and the fourth adds just one. Note that this tree is what we call a caterpillar.}\label{fig:draws}
\end{figure}
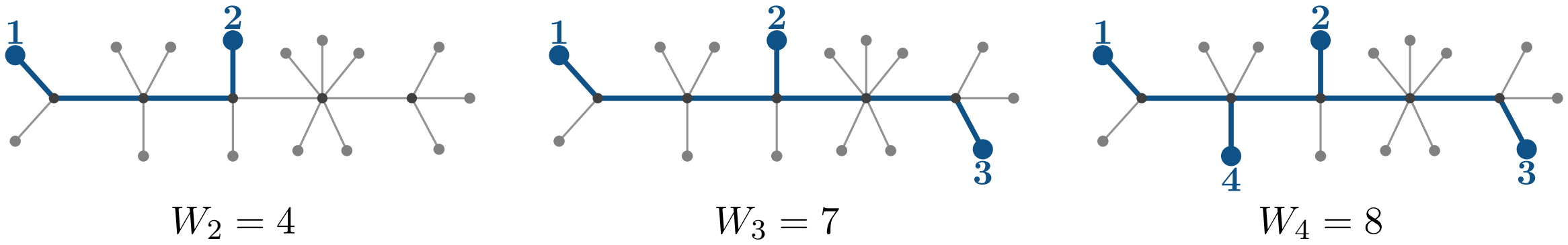

Sample the leaves of a tree uniformly without replacement. The first two leaves span a path. Each subsequent leaf adds a path from that leaf to the subtree already spanned. After each draw, we record the total length of the subtree (Figure~\ref{fig:draws}).

Evans and Lanoue~\cite{evans2018recovering} asked whether the joint distribution of these lengths determines the tree. They answered this question affirmatively for several special classes of trees, including catepillars (see \cref{fig:draws}), ultrametric trees, and trees with edge lengths in general position. In this paper, we answer the question affirmatively in full generality. In fact, it suffices to know the joint distribution of the lengths at every choice of three sampling times.

More precisely, let $T$ be a finite tree with $n$ leaves and positive edge lengths. Order the leaves uniformly at random and let $W_k$ be the length of the smallest subtree containing the first $k$ leaves. Write $L_T$ for the joint law of $(W_2,\ldots,W_n)$ and, for $p\ge1$, let
\[
 \mathcal M_p(T)=\big(\operatorname{Law}((W_i)_{i\in I})\big)_{
 I\subseteq\{2,\ldots,n\},\ 1\le |I|\le p}
\]
be the family of marginals of order at most $p$. Subdividing an edge into two whose lengths sum to the original length leaves every $W_k$ unchanged. We therefore restrict attention to \emph{reduced} trees, those with no vertices of degree two\footnote{Prof. Steven Evans calls them \textit{simple} trees \cite{evans2018recovering}.}.

\begin{theorem}\label{thm:main}
Let $T$ be a finite reduced tree with $n\ge2$ leaves and positive real edge lengths. Then $\mathcal M_3(T)$ determines $T$ up to a length-preserving isomorphism.
\end{theorem}

Evans and Lanoue~\cite{evans2018recovering} observed that
the distribution of $W_2$ alone does not determine the tree. In fact, even knowing the distribution of every $W_k$
separately does not suffice (Appendix~\ref{app:example}).

\paragraph{Relation to earlier work.}

When the leaves are labelled, the distance between each pair determines the reduced tree~\cite{buneman1971recovery}. Pachter and Speyer~\cite{pachter2004reconstructing} proved the analogous result for the lengths spanned by all specified $k$-subsets when $k\ge3$ and $n\ge2k-1$. In our setting, we do not know which subsets of leaves give rise to which lengths, but we know how the lengths change as leaves are added.

Evans and Lanoue~\cite[Theorems~1.3--1.6, 1.10 and~1.11]{evans2018recovering} proved reconstruction for stars, for trees with at most four leaves, and within several classes of arbitrary size. These include trees with edge lengths in general position, ultrametric trees and, for unit edges, caterpillars, $(k+1)$-valent trees and rooted $k$-ary trees, $k\ge2$. ``In general position'' means that the length of a subtree uniquely specifies its set of edges within the tree. ``With unit edges'' means that the edges are of length $1$, i.e. length counts only the edges. In this paper, Theorem~\ref{thm:main} establishes reconstruction for all trees and answers Question~10.3 of Evans and Lanoue~\cite{evans2018recovering}.

Evans and Lanoue~\cite[Question~10.1] {evans2018recovering} also asked whether the distribution of a random tree can be recovered from the joint distribution of $(W_2,\ldots,W_n)$. In Appendix~\ref{sec:random}, we show that the answer is no in general, even for trees with three leaves, but yes for ultrametric trees.

\section{Setup}\label{sec:setup}

\subsection{Notation}

Write $\mathcal L$ for the leaf set of $T$ and $\ell(e)$ for the length of an edge $e$. For nonempty $S\subseteq\mathcal L$, let $\operatorname{span}(S)$ be the smallest subtree containing $S$. Its length is
\[
 w(S)=\sum_{e\in E(\operatorname{span}(S))}\ell(e),
\]
where $E(\operatorname{span}(S))$ is the edge set of this subtree. Thus $w(S)$ is the total length needed to connect the leaves in $S$, counting each edge only once. A single leaf spans no edges, so $w(S)=0$ when $|S|=1$. Set $w(\varnothing)=0$.

Let $S_k$ be the set of the first $k$ leaves in a uniformly random ordering of $\mathcal L$. Write
\[
 W_k=w(S_k),\qquad X_k=W_k-W_{k-1}\quad (2\le k\le n),
\]
where $W_1=0$. Thus $X_k$ is the distance from the $k$th leaf to the span of $S_{k-1}$. Following Evans and Lanoue~\cite{evans2018recovering}, we call $(W_2,\ldots,W_n)$ the \emph{random length sequence}. Its joint distribution is $L_T$. We call $(W_2,\ldots,W_k)$ the prefix of size $k$.

For $|S|\ge2$, let $L_S$ denote the distribution of the random length sequence obtained by ordering the leaves of $S$ uniformly at random. Suppressing a vertex of degree two and adding the lengths of its incident edges preserves all span lengths. When $n=2$, $W_2$ gives the length of the only edge of the reduced tree. We therefore assume $n\ge3$ in the proof of Theorem~\ref{thm:main}. 

\subsection{Reduction to integer edge lengths}\label{sec:real}

We shall encode subtree lengths as exponents of a polynomial.
It is therefore convenient to assume that all edge lengths
are positive integers. We show that this entails no loss
of generality.

Suppose $\mathcal M_3(T)=\mathcal M_3(T')$. Rounding the
edge lengths individually may destroy equalities between
subtree lengths~\cite[Section~1.2]{evans2018recovering}.
To preserve these equalities, we use an additive map.

Let $E$ be the set of edge lengths appearing in $T$ or $T'$,
and define
\[
    V:=\operatorname{span}_{\mathbb Q}E
    =\left\{\sum_{\ell\in E}a_\ell\ell:
    a_\ell\in\mathbb Q\right\}.
\]
Choose a basis $b_1,\ldots,b_r$ of $V$ over $\mathbb Q$.
Approximate each $b_i$ by a rational number $c_i$ and
define $\phi:V\to\mathbb Q$ by
\[
    \phi\left(\sum_{i=1}^r a_i b_i\right)
    :=\sum_{i=1}^r a_i c_i,
    \qquad a_i\in\mathbb Q.
\]
Since $E$ is finite, sufficiently close approximations
ensure that $\phi$ is positive and injective on $E$.
Clearing denominators, we may further assume that
$\phi(E)\subseteq\mathbb Z_{>0}$.

By additivity, replacing each edge length $\ell$ by
$\phi(\ell)$ transforms the random length sequence of
either tree into
\[
    \bigl(\phi(W_2),\ldots,\phi(W_n)\bigr).
\]
Thus the transformed trees still have identical marginals
of order at most three. Since $\phi$ is injective on $E$,
any length-preserving isomorphism between the transformed
trees also preserves the original edge lengths. It therefore
suffices to prove Theorem~\ref{thm:main} for positive
integer edge lengths.

\subsection{Rooted and unrooted generating polynomials}\label{sec:poly}

Fix a vertex $v$. We can connect the leaves in $S$ to one another, or we can require that the connecting subtree also contain $v$. In the latter case its length is
\[
 h_v(S)=\sum_{e\in E(\operatorname{span}(S\cup\{v\}))}\ell(e).
\]
In the terminology of phylogenetic diversity, $w(S)$ and $h_v(S)$ are the unrooted and rooted phylogenetic diversities of $S$, respectively~\cite{nipperess2013mean}. Here we use the same definition of span for any nonempty set of vertices. In particular, $h_v(\varnothing)=0$. For nonempty $S$, the extra length $h_v(S)-w(S)$ is the distance from $v$ to the span of $S$.

For any set $A\subseteq\mathcal L$ of available leaves, define
\[
 U_A(x,y)=\sum_{S\subseteq A}x^{|S|}y^{w(S)},\qquad
 P_{A,v}(x,y)=\sum_{S\subseteq A}x^{|S|}y^{h_v(S)}.
\]
Both polynomials count choices of leaves by sample size and length. Writing $[x^ky^m]$ for the coefficient of $x^ky^m$, we have
\[
 \begin{aligned}
 [x^ky^m]U_A     &=\#\{S\subseteq A: |S|=k,\ w(S)=m\},\\
 [x^ky^m]P_{A,v} &=\#\{S\subseteq A: |S|=k,\ h_v(S)=m\}.
 \end{aligned}
\]
For instance, $[x^2y^m]U_A$ counts pairs of leaves at distance $m$, while $[xy^m]P_{A,v}$ counts leaves at distance $m$ from $v$.

For the whole tree, write $U_T=U_{\mathcal L}$ and $P_{T,v}=P_{\mathcal L,v}$. The one-dimensional marginals determine $U_T$. Indeed, each of the $\binom nk$ possible samples is equally likely, so
\begin{equation}\label{eq:marginal}
 [x^k]U_T=\binom nk\E[y^{W_k}],\qquad 2\le k\le n.
\end{equation}
The empty set contributes $1$ and the singletons contribute $nx$. Equation~\eqref{eq:marginal} extends by linearity to weighted sums of distributions on trees with the same number of leaves. Unless specified otherwise, degree refers to $x$ over $\mathbb Q(y)$.

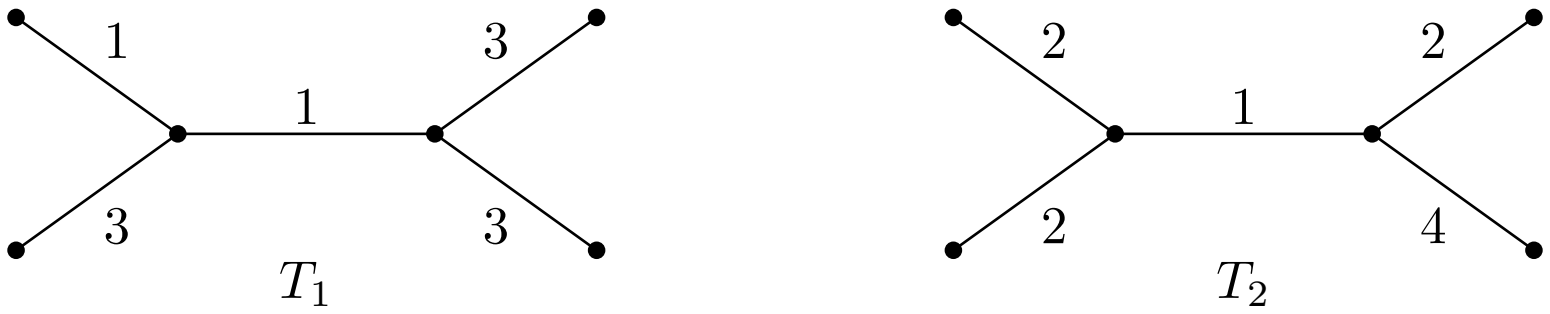
\begin{figure}[!ht]
\centering
% Graph of each weighted quartet. Edge labels denote lengths.
\begin{tikzpicture}[x=1cm,y=1cm,line width=.5pt,every node/.style={font=\small,inner sep=1.6pt}]
\foreach \offset/\i/\a/\b/\c/\d in {0/1/1/3/3/3,6.2/2/2/2/2/4}{
 \begin{scope}[xshift=\offset cm]
 \draw (-.85,0) -- node[above] {$1$} (.85,0);
 \draw (-.85,0) -- node[above right,pos=.54,inner sep=2.2pt] {$\a$} (-1.92,.77);
 \draw (-.85,0) -- node[below right,pos=.54,inner sep=2.2pt] {$\b$} (-1.92,-.77);
 \draw (.85,0) -- node[above left,pos=.54,inner sep=2.2pt] {$\c$} (1.92,.77);
 \draw (.85,0) -- node[below left,pos=.54,inner sep=2.2pt] {$\d$} (1.92,-.77);
 \foreach \X in {-1,1}{
  \fill (\X*.85,0) circle (1.65pt);
  \foreach \Y in {-1,1}{\fill (\X*1.92,\Y*.77) circle (1.65pt);}
 }
 \node[below] at (0,-.78) {$T_{\i}$};
 \end{scope}
}
\end{tikzpicture}
\caption{Two trees with pairwise distances $4,5,5,6,7,7$. Edge labels give lengths.}\label{fig:quartets}
\end{figure}

Let $A$ be the two leftmost leaves in each tree in Figure~\ref{fig:quartets}, and let $v$ be their common neighbour. In both trees $U_A=1+2x+x^2y^4$. Connecting each sample to $v$ gives
\[
 P_{A,v}(x,y)=
 \begin{cases}
  1+x(y+y^3)+x^2y^4 & \text{in }T_1,\\
  1+2xy^2+x^2y^4 & \text{in }T_2.
 \end{cases}
\]
The pair spans length four in both trees. The singleton terms tell us how that length is divided at $v$. In $T_1$ the leaves are at distances one and three from $v$, whereas in $T_2$ both are at distance two.

A \emph{branch} at $v$ consists of a component of $T-v$ together with the edge joining it to $v$, called its \emph{stem}. Identify each branch with its leaf set $A$. For an internal vertex $v$,
\[
 h_v(S)=\sum_{A\text{ a branch at }v}h_v(S\cap A),
 \qquad
 P_{T,v}=\prod_{A\text{ a branch at }v}P_{A,v}.
\]
Indeed, paths to $v$ from different branches share no edges. Choosing one subset in each branch gives a unique sample, and multiplying the corresponding monomials adds both the sample sizes and the lengths. To recover the branches by factorization, we show that each branch polynomial is irreducible.

\begin{lemma}[Rooted reconstruction]\label{lem:root}
For positive integer edge lengths, $P_{T,o}$ determines the tree rooted at $o$ up to suppression of nonroot vertices of degree two. Here the leaves are the terminal descendants other than $o$.
\end{lemma}

This is Burghart's theorem for rooted forests~\cite[Theorem~9]{burghart2023polynomial}. Subdivide each edge into unit edges and remove $o$. Each remaining vertex represents its incoming edge, so the resulting forest gives Burghart's polynomial with the variables interchanged. We include a proof that also shows how to recover the stem lengths.

\begin{proof}
Suppress all nonroot vertices of degree two. Consider a branch at $o$ with leaf set $A$, stem length $t$ and $q=|A|$ leaves. Its polynomial is
\[
 R(x,y):=P_{A,o}(x,y)=\sum_{S\subseteq A}x^{|S|}y^{h_o(S)}.
\]
Thus $[x^ky^m]R$ counts the ways to choose $k$ leaves in this branch whose connection to $o$ has length $m$, including the stem whenever $k>0$.

If $q=1$, then $R=1+xy^t$. Otherwise the far endpoint $c$ of the stem has $r\ge2$ child branches with leaf sets $A_1,\ldots,A_r$. Define
\[
 R_i(x,y):=P_{A_i,c}(x,y)=\sum_{S\subseteq A_i}x^{|S|}y^{h_c(S)},
 \qquad 1\le i\le r.
\]
Here $[x^ky^m]R_i$ counts $k$-leaf samples in the $i$th child branch whose paths to $c$ have total length $m$, counting shared edges once. To reach $o$, every nonempty sample must traverse the stem once, however many child branches it meets. Hence
\[
 R=1+y^t\Bigl(\prod_{i=1}^r R_i-1\Bigr).
\]
Subtracting $1$ before multiplying by $y^t$ excludes the empty sample, which uses no edges.

Setting $y=1$ counts samples by size alone, so $R(x,1)=(1+x)^q$. With $u=1+x$ we have $R(u-1,1)=u^q$. Thus every coefficient of $R(u-1,y)$ in $u$ except the leading one is divisible by $y-1$. The constant coefficient has a simple zero at $y=1$. Indeed,
\[
 R(-1,y)=1-y^t+O((y-1)^2),
\]
because for $q>1$ at least two child factors vanish at $(-1,1)$, while for $q=1$ the identity is exact. Eisenstein's criterion at $y-1$ gives irreducibility over $\mathbb Q(y)$.

Consequently, the irreducible factors of $P_{T,o}$, normalized by $R(0,y)=1$, are precisely the branch polynomials, with multiplicities. The same expansion gives $t=-\partial_yR(-1,1)$. If $q=\deg_x R>1$, removing the stem leaves the product
\[
 1+y^{-t}(R-1)=\prod_i R_i.
\]
Factoring recursively recovers every branch.
\end{proof}

\section{The distance between two sampled subtrees}\label{sec:cut}

\subsection{An inclusion--exclusion identity}

Let $S$ be the first $s$ leaves sampled and $Q=\{u,v\}$ the next two. How much more length does the first of these two leaves add, on average, than the second?

\begin{figure}[!ht]
\centering
% The dashed line is a portion of the previously spanned subtree.
\begin{tikzpicture}[x=1cm,y=1cm,line width=.5pt,every node/.style={font=\small,inner sep=2pt}]
\foreach \offset in {0,6.2}{\draw[densely dashed] (\offset-1.7,0)--(\offset+1.7,0);}
\draw (-.64,0)--node[left,xshift=-1pt] {$a$} (-1.12,1.15);
\draw (.64,0)--node[right,xshift=1pt] {$b$} (1.12,1.15);
\draw (6.2,0)--node[right] {$t$} (6.2,.53);
\draw (6.2,.53)--node[above,yshift=1.5pt] {$a$} (5.24,1.15);
\draw (6.2,.53)--node[above,yshift=1.5pt] {$b$} (7.16,1.15);
\foreach \x/\y in {-.64/0,.64/0,-1.12/1.15,1.12/1.15,6.2/0,6.2/.53,5.24/1.15,7.16/1.15}{
 \fill (\x,\y) circle (1.65pt);
}
\foreach \pos/\name in {-1.12/u,1.12/v,5.24/u,7.16/v}
 \node[above] at (\pos,1.19) {$\name$};
\draw[line width=1.5pt,blue!55!black] (6.2,0)--(6.2,.53);
\node[below] at (0,-.1) {$(a,b),\ (b,a)$};
\node[below] at (6.2,-.1) {$(t+a,b),\ (t+b,a)$};
\end{tikzpicture}
\caption{The dashed line is part of the span of $S$. Below each tree are the two possible pairs of increments. On the right, whichever leaf comes first contributes the segment of length $t$.}\label{fig:cut}
\end{figure}
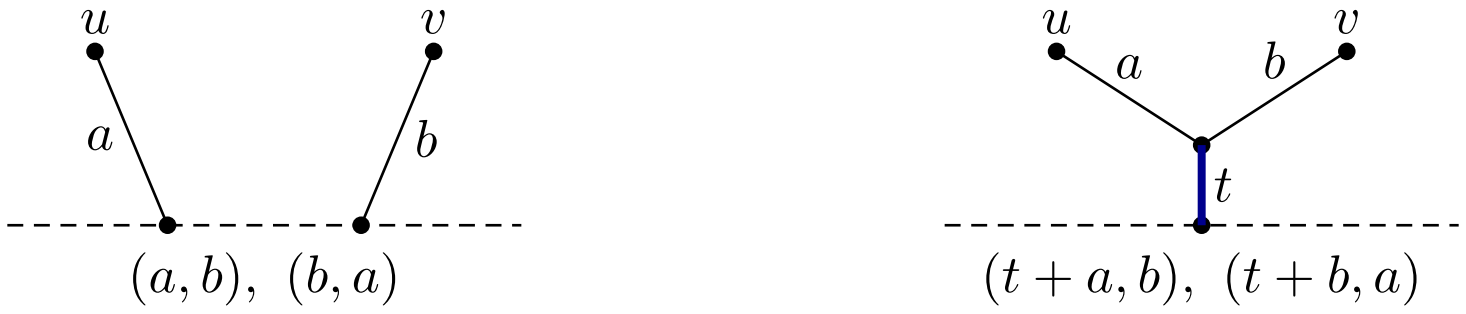

In Figure~\ref{fig:cut} (right), the two orders are equally likely. The mean difference is
\[
 \tfrac12\bigl((t+a)-b\bigr)+\tfrac12\bigl((t+b)-a\bigr)=t.
\]
The lengths $a$ and $b$ cancel. What remains is the distance from the span of $S$ to the path joining $u$ and $v$.

For disjoint nonempty sets $S,Q$ of leaves, let $D(S,Q)$ be the distance between their spans, zero if they meet. Both cases in Figure~\ref{fig:cut} give
\[
 \E[2W_{s+1}-W_s-W_{s+2}\mid S,Q]=D(S,Q),\qquad |Q|=2.
\]
For larger $Q$, we use inclusion--exclusion to measure the path shared by all the new leaves.

\begin{lemma}[Gap identity]\label{lem:gap}
For disjoint nonempty sets of leaves $S$ and $Q$,
\begin{equation}\label{eq:gap}
 D(S,Q)=\sum_{R\subseteq Q}(-1)^{|R|+1}w(S\cup R).
\end{equation}
Let $S$ consist of the first $s$ leaves and $Q$ of the next $q$ in a uniformly random ordering, where $s,q\ge1$ and $s+q\le n$. For any function $f$ of $(W_1,\ldots,W_s,W_{s+q})$,
\begin{equation}\label{eq:average}
 \E[f D(S,Q)]=\sum_{j=0}^q(-1)^{j+1}\binom qj\E[f W_{s+j}].
\end{equation}
\end{lemma}

\begin{proof}
For each leaf of $Q$, follow the path to its first point of contact with the span of $S$. The edges common to all these paths are precisely those separating $S$ from $Q$. For $R\subseteq Q$, the union of the paths from $R$ has length $w(S\cup R)-w(S)$. Inclusion--exclusion gives
\[
 D(S,Q)=\sum_{\varnothing\ne R\subseteq Q}(-1)^{|R|+1}
 \bigl(w(S\cup R)-w(S)\bigr),
\]
which is~\eqref{eq:gap} since the coefficient of $w(S)$ is $-1$.

Fix the first $s$ leaves in order and the next $q$ as a set. This fixes $f$, while the first $j$ leaves of $Q$ form a uniform $j$-subset. Thus the conditional mean of $W_{s+j}$ is the average of $w(S\cup R)$ over the $\binom qj$ subsets of size $j$. Grouping by $j$ in~\eqref{eq:gap}, multiplying by $f$ and taking expectations gives~\eqref{eq:average}.
\end{proof}

In particular, if $f$ depends on $W_s$ and $W_{s+q}$, each term requires at most one further length, $W_{s+j}$. Thus $\mathcal M_3$ determines the mean gap conditional on the lengths before and after the $q$ draws.

\subsection{Deleting a branch}

Suppose $S$ and $Q$ partition the leaves of $T$. Since
$T$ has no vertices of degree two, their spans either
intersect or are joined by a single edge. In the latter
case, $D(S,Q)$ is the length of that edge.

For each edge of length $t$, let $A$ and $C$ denote
the leaf sets on its two sides. For $1\le a\le n-2$,
define the \emph{deletion measure}
\begin{equation}\label{eq:deletion}
 \D_a L_T:=\sum_{|A|=a}tL_C,
 \qquad
 \int f\,d(\D_a L_T)
 =\binom na\E[fD(S,Q)],
\end{equation}
where the sum counts both orientations and $f$ is any
function of $(W_2,\ldots,W_{n-a})$.

Indeed, the last $a$ leaves form a uniformly chosen set
$Q$. Only choices corresponding to an edge cut contribute
to the expectation, and the remaining leaves are uniformly
ordered.

By~\eqref{eq:average}, $\mathcal M_3$ determines all
two-dimensional marginals of $\D_a L_T$. In particular,
the means $\E W_k$ determine its total mass.

\subsection{Moving the root}

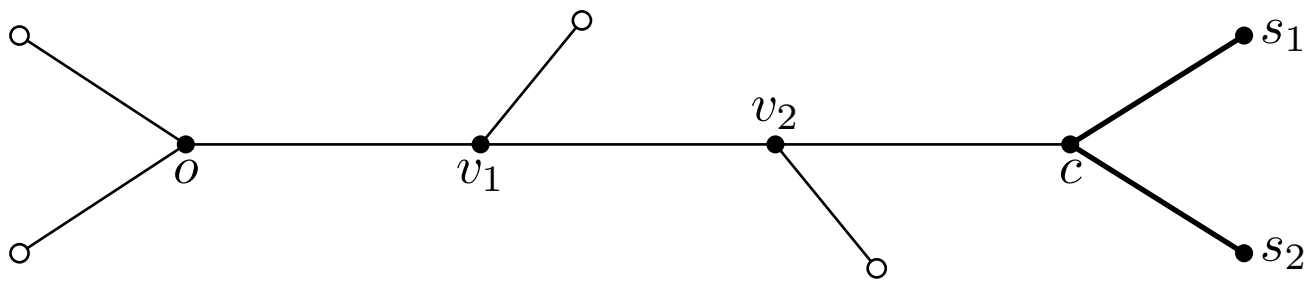
\begin{figure}[!ht]
\centering
\begin{tikzpicture}[x=1cm,y=1cm,line width=.5pt,every node/.style={font=\small,inner sep=2.7pt}]
\draw (-1.1,.72)--(0,0)--(-1.1,-.72) (1.95,0)--(2.62,.82) (3.9,0)--(4.57,-.82);
\draw (0,0)--(5.85,0);
\draw[line width=1pt] (7,.72)--(5.85,0)--(7,-.72);
\foreach \x/\y in {-1.1/.72,-1.1/-.72,2.62/.82,4.57/-.82}
 \draw[fill=white] (\x,\y) circle (1.7pt);
\foreach \x/\y in {0/0,1.95/0,3.9/0,5.85/0,7/.72,7/-.72}
 \fill (\x,\y) circle (1.7pt);
\node[below] at (0,0) {$o$};
\node[below] at (1.95,0) {$v_1$};
\node[above] at (3.9,0) {$v_2$};
\node[below] at (5.85,0) {$c$};
\node[right] at (7,.72) {$s_1$};
\node[right] at (7,-.72) {$s_2$};
\end{tikzpicture}
\caption{For $Q=\{s_1,s_2\}$ only the three edges from $o$ to $c$ contribute. The two terms at $v_1$ cancel, as do the two at $v_2$. The bold path is the span of $Q$.}\label{fig:path}
\end{figure}

Connecting $Q$ to a root $v$ adds the distance from $v$ to the span of $Q$. In Figure~\ref{fig:path}, this distance is zero at $c$ and increases by the length of each edge as we move the root towards $o$. We keep track of these changes as follows.

For a set of available leaves $A$, put
\[
 K_{A,v}(x,y)=\sum_{\varnothing\ne Q\subseteq A}
 x^{|Q|}y^{h_v(Q)}\bigl(h_v(Q)-w(Q)\bigr).
\]
For $q$-leaf samples of rooted length $m$, $[x^qy^m]P_{A,v}$ counts the samples and $[x^qy^m]K_{A,v}$ sums their distances to $v$. Samples meeting two branches at $v$ already span $v$, so $K$ adds over branches.

Move the root across an edge $pc$ of length $t$ from $c$ on side $A$ to $p$. For every nonempty $Q\subseteq A$, both its rooted length and its distance to the root increase by $t$. Hence
\begin{equation}\label{eq:jump}
 J_A:=K_{A,p}-K_{A,c}=(y^t-1)K_{A,c}+ty^t(P_{A,c}-1).
\end{equation}
The subtraction of one excludes the empty sample. For a pendant edge $A=\{c\}$, we have $P_{A,c}=1+x$ and $K_{A,c}=0$.

\begin{lemma}[Moving the root]\label{lem:cut}
For $1\le a<n$, the marginals $\mathcal M_3(T)$ determine the polynomial
\[
 \mathcal J_a(x,y):=\sum_{|A|=a}J_A(x,y),
\]
where the sum is over oriented cuts. For any internal root $o$, orient each edge away from $o$ and let $A$ be the side away from $o$. Then
\begin{equation}\label{eq:telescope}
 K_{\mathcal L,o}=\sum_{A\text{ away from }o}J_A.
\end{equation}
\end{lemma}

\begin{proof}
Fix $Q\ne\varnothing$. At distance $u$ from its span, its contribution to $K$, apart from $x^{|Q|}$, is $g_Q(u)=u y^{w(Q)+u}$. The outward sides containing $Q$ correspond exactly to the edges between $o$ and the span of $Q$. The changes in $g_Q$ telescope along this path, starting at $g_Q(0)=0$ (Figure~\ref{fig:path}). Summing over $Q$ gives~\eqref{eq:telescope}.

Now stop at the span of $S$ instead of $o$. If the spans are disjoint, then
\[
 w(S\cup Q)-w(S)=w(Q)+D(S,Q).
\]
Thus the changes sum to $D(S,Q)y^{w(S\cup Q)-w(S)}$. If the spans meet, this expression is zero and no edge separates them.

Sum over ordered pairs of disjoint sets of sizes $s,q\ge1$ with $s+q\le n$. For each cut with $Q\subseteq A$ and $|A|=a$ there are $\binom{n-a}{s}$ choices of $S$ on the opposite side. Hence
\begin{equation}\label{eq:recover}
 \sum_{S,Q}D(S,Q)y^{w(S\cup Q)-w(S)}
 =\sum_{a=q}^{n-s}\binom{n-a}{s}[x^q]\mathcal J_a .
\end{equation}
Divide the left side by $\binom ns\binom{n-s}q$. The result is $\E[fD(S,Q)]$ with $f=y^{W_{s+q}-W_s}$, which is known by~\eqref{eq:average} from the laws of $(W_s,W_{s+j},W_{s+q})$.

For fixed $q$, start with $s=n-q$. The right side gives $[x^q]\mathcal J_q$. Each decrease of $s$ by one introduces one new coefficient, $[x^q]\mathcal J_{n-s}$, with multiplier one. Continuing to $s=1$ and varying $q$ recovers every coefficient, since the constant terms vanish.
\end{proof}

\section{Reconstruction when the most balanced cut is unique}\label{sec:main}

In Figure~\ref{fig:quartets}, the middle edge of $T_1$ is the only edge that separates two leaves from two others. Cutting it gives two trees rooted at the endpoints of the cut. To reconstruct $T_1$, we need only their rooted polynomials and the length of the middle edge. We need not distinguish left from right.

\subsection{How can we tell whether the cut is unique?}\label{sec:locate}

The \emph{split size} of an edge is the smaller of the leaf counts on its two sides. Let $d$ be the largest split size and call an edge attaining $d$ a \emph{maximizing edge}. By positivity of the weights in~\eqref{eq:deletion},
\[
 d=\max\{1\le a\le n/2:\D_a L_T\ne0\}.
\]
If $d=1$, $T$ is a star since an internal edge has at least two leaves on either side. The last increment $X_n$ is the length of a uniformly chosen arm, so its law gives all arm lengths with multiplicity. Assume $d\ge2$.

If $2d=n$, the cut is unique. Moving away from it in either direction leaves strictly fewer leaves ahead, since every intervening vertex has a side branch.

If $2d<n$, direct each edge towards its larger side. No vertex has two outgoing edges, since two disjoint branches cannot both contain a majority of the leaves. The outdegrees sum to the number of vertices minus one, so there is a unique sink $o$, the \emph{leaf centroid}. Moving away from $o$ again leaves strictly fewer leaves ahead. Thus the maximizing edges are precisely the stems of the largest branches at $o$.

Let $A_1,\ldots,A_m$ be these branches, with complements $C_i$ and stem lengths $t_i$. The length spanned by $A_i$ and the length lost on removing it are, respectively,
\[
 a_i=w(A_i),\qquad b_i=W_n-w(C_i)=a_i+t_i.
\]
The \emph{intrinsic length} $a_i$ excludes the stem. The \emph{loss} $b_i$ includes it, since $A_i$ spans the far endpoint and $C_i$ spans $o$.

Under $\D_{n-d}L_T$ the final length is $a_i$ with weight $t_i$. Under $\D_dL_T$ it is $W_n-b_i$ with the same weight. Thus we know
\begin{equation}\label{eq:atoms}
 \mu=\sum_i t_i\delta_{a_i},\qquad \nu=\sum_i t_i\delta_{b_i}.
\end{equation}
Here $\delta_u$ is unit mass at $u$. Two distinct losses imply a tie. If all losses equal $b$, each branch of intrinsic length $a$ has stem length $b-a$, so
\begin{equation}\label{eq:count}
 \#\{i:a_i=a\}=\frac{\mu(\{a\})}{b-a}.
\end{equation}
Summing over $a$ gives $m$. Thus even the two-dimensional marginals tell us whether the most balanced cut is unique.

\subsection{Recovering the two sides}\label{sec:edge}

Suppose the cut is unique, with sides $A,C$ and endpoints $p,c$. Its length $t$ is the mass of $\D_dL_T$, halved when $2d=n$ since both orientations then occur. Retain $p,c$ as roots even if their degrees drop to two. Write $P_A=P_{A,p}$ and $P_C=P_{C,c}$. We recover the unordered pair $P_A-1,P_C-1$ from its product and sum.

\lead{The product.}
Which samples use the cut edge? Exactly those with leaves on both sides. Such a sample connects its two parts to $p$ and $c$ and uses the edge between them once. Hence
\[
 y^t(P_A-1)(P_C-1)=U_T-U_A-U_C+1.
\]
On the right we have removed all samples confined to one side and restored the empty sample, which was subtracted twice.

We know $U_T$ from~\eqref{eq:marginal}. We also know $U_A+U_C$. For an unequal split the two deletion measures are $tL_C$ and $tL_A$. For an equal split we have only $t(L_A+L_C)$, but applying~\eqref{eq:marginal} and dividing by $t$ still gives the required sum.

\lead{The sum.}
Write $K_A=K_{A,p}$ and $K_C=K_{C,c}$. Orient all remaining edges away from the cut. Each outward side contains fewer than $d$ leaves. For an equal split it lies strictly inside one half. For an unequal split it lies strictly inside the largest branch or in one of the smaller branches at $o$. The opposite side always has more than $d$ leaves. Thus~\eqref{eq:telescope} on the two sides gives
\[
 K_A+K_C=\sum_{a<d}\mathcal J_a.
\]
Now move each root across the cut edge. By~\eqref{eq:jump},
\[
 J_A+J_C
 =(y^t-1)(K_A+K_C)+ty^t(P_A+P_C-2).
\]
The left side is $\mathcal J_d+\mathcal J_{n-d}$ for an unequal split and $\mathcal J_d$ for an equal split. Lemma~\ref{lem:cut} therefore gives $P_A+P_C-2$.

\lead{Reconstruction.}
If $\pi$ and $\sigma$ are the product and sum just found, the roots of $u^2-\sigma u+\pi$ are $P_A-1$ and $P_C-1$, counted with multiplicity. For example, in $T_1$ the two rooted polynomials are
\[
 (1+xy)(1+xy^3)\qquad\text{and}\qquad (1+xy^3)^2.
\]
Lemma~\ref{lem:root} recovers both rooted trees. Joining the roots by an edge of length $t$ recovers $T$ in either order.

\section{Reconstruction when several edges tie}\label{sec:ties}

\begin{figure}[!ht]
\centering
\begin{tikzpicture}[scale=1.05,line width=.52pt,every node/.style={font=\small,inner sep=2pt}]
 \coordinate (o) at (0,0);
 \draw (o)--(0,1.23) node[above=2.2pt] {$B$};
 \fill (0,1.23) circle (1.6pt);
 \node[below=1.8pt] at (o) {$o$};
 \fill (o) circle(1.7pt);
 \foreach \sx/\sy/\idx/\wt in {-1/1/1/1,-1/-1/2/1,1/1/3/2,1/-1/4/2}{
   \begin{scope}[xscale=\sx,yscale=\sy]
   \draw (0,0)--(2.2,.84)--(3.3,1.26) (2.2,.84)--(3.3,.42);
   \fill (2.2,.84) circle(1.7pt);
   \fill (3.3,1.26) circle(1.6pt);
   \fill (3.3,.42) circle(1.6pt);
   \node at (1.12,.69) {$\wt$};
   \node at (3.82,.84) {$A_{\idx}$};
   \end{scope}
 }
\end{tikzpicture}
\caption{Four largest branches at the centroid. The numbers label their stems. All other edges have length one. The smaller part $B$ consists of a single leaf.}\label{fig:tie}
\end{figure}
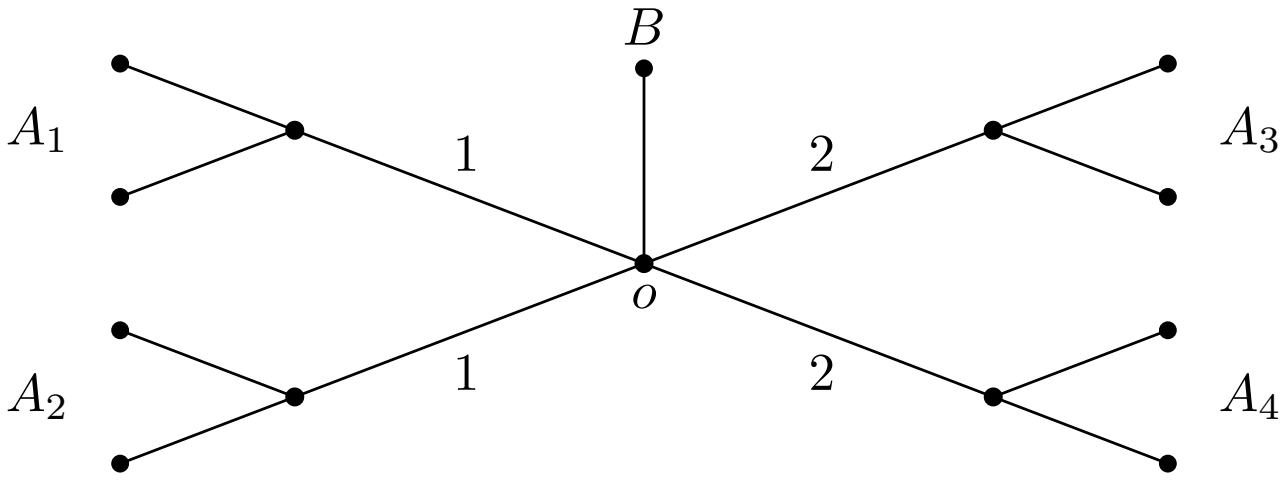

In Figure~\ref{fig:tie}, a loss of four tells us that we removed either $A_3$ or $A_4$. A loss of eight after two deletions tells us that we removed both. Thus we can sometimes identify a pair of branches even when we cannot tell them apart.

Suppose $m\ge2$. The $m$ largest branches meet at the leaf centroid $o$. Let $B$ consist of the $r=n-md$ leaves in the smaller branches. Write
\[
 P_i=P_{A_i,o},\qquad V_i=P_{C_i,o},\qquad G=P_{B,o}.
\]
Thus $P_i$ describes branch $i$ including its stem, $V_i$ its complement, and $G$ all smaller branches together. By Lemma~\ref{lem:root} it suffices to recover
\[
 F=P_{T,o}=G\prod_{i=1}^m P_i=P_iV_i.
\]

\subsection{When one branch suffices}\label{sec:high}

Any sample of more than $d$ leaves meets at least two branches, so it already spans $o$. Hence
\begin{equation}\label{eq:degree}
 \deg(F-U_T)\le d,\qquad \deg(V_i-U_{C_i})\le d.
\end{equation}
We call the coefficients of $x^k$ for $k>d$ the \emph{high coefficients}. We know these for $F$ from $U_T$.

Suppose two candidates $F,F'$ share a factor $P$ of degree at least $d$. Then $P$ divides $F-F'$, and so does $x$ since both constant terms are one. As $P(0,y)\ne0$, their product $xP$ divides $F-F'$. But $\deg(F-F')\le d$, so $F=F'$.

We can sometimes recover such a factor by long division using only the high coefficients.

\begin{lemma}[Division with missing coefficients]\label{lem:division}
Let $H,R$ have prescribed degrees with $\deg H\ge d+\deg R$. Suppose we know $H$ above degree $d$ and $HR$ above degree $\deg H$. These data and the constant term of $R$ determine $R$.
\end{lemma}
\begin{proof}
For two candidates $(H,R)$ and $(H^\prime,R^\prime)$,
\[
 H(R-R')=(HR-H'R')-(H-H')R'.
\]
The first term on the right has degree at most $\deg H$ and the second at most $d+\deg R'\le\deg H$. Thus $R-R'$ is constant, hence zero.
\end{proof}

Take $H=V_i$ and $R=P_i$. Since $\deg V_i=n-d$, $\deg P_i=d$ and $P_i(0,y)=1$, the high coefficients of one $V_i$ determine $P_i$ and hence $F$ whenever $n\ge3d$. There are two ways to obtain these coefficients.

\lead{A unique loss.}
If $b_i$ occurs once, restrict $\D_dL_T$ to sequences ending at $W_n-b_i$ and normalize. This gives the law on $C_i$. Each marginal uses only the final length and one other coordinate, so $\mathcal M_3$ gives $U_{C_i}$ and hence the high coefficients of $V_i$.

\lead{A unique intrinsic length.}
Take the first $d$ leaves $S$ and the next $q>d$ leaves $Q$. Since $Q$ spans $o$, a positive gap requires $S$ to lie in one branch and hence to fill it. For $S=A_i$ the gap is $t_i$ and $Q$ adds length $t_i+h_o(Q)$. Thus
\begin{equation}\label{eq:raw}
 \sum_{\substack{S,Q\text{ disjoint}\\|S|=d,\ |Q|=q,\ w(S)=a}}
 D(S,Q)y^{w(S\cup Q)-w(S)}
 =\sum_{i:a_i=a}t_i y^{t_i}[x^q]V_i .
\end{equation}
As in~\eqref{eq:recover}, we obtain the left side from~\eqref{eq:average}. The restriction $W_d=a$ uses a coordinate already present in the exponent. For $a=a_i$ the sum on the right has one term, with $t_i=\mu(\{a_i\})$. Division by $t_i y^{t_i}$ gives $[x^q]V_i$.

\subsection{Deleting several branches at once}\label{sec:multiple}

In Figure~\ref{fig:tie}, suppose four leaves remain unseen. Squaring the missing length counts ordered pairs of missing edges, weighted by their lengths. Which pairs have all four unseen leaves below them? Since each edge has at most two descendant leaves, only two distinct stems can do so. Inclusion--exclusion selects exactly these pairs. The same argument works for $j$ branches using just one additional coordinate.

\begin{lemma}[Simultaneous deletion]\label{lem:multi}
Root $T$ at $o$. Let $j\ge1$ be an integer and $k=n-jd>d$. For $I\subseteq\{1,\ldots,m\}$ put $C_I=\mathcal L\setminus\bigcup_{i\in I}A_i$. For any function $f$ of the prefix of size $k$,
\begin{equation}\label{eq:multi}
 \sum_{|I|=j}\Big(\prod_{i\in I}t_i\Big)\E_{C_I} f
 =\frac{\binom n{jd}}{j!}
 \sum_{q=0}^{jd}(-1)^{jd-q}\binom{jd}{q}\,
       \E\big[f\,(W_n-W_{n-q})^j\big],
\end{equation}
where $\E_{C_I}$ is expectation under $L_{C_I}$. Since $W_n$ is constant, each term needs at most one coordinate in addition to those used by $f$.
\end{lemma}

\begin{proof}
Fix the first $k$ leaves in order and let $R$ be the $jd$ unseen leaves. Since $k>d$, the first $k$ span $o$. An edge $e$ is missing after $n-q$ draws precisely when all its descendant leaves $D_e$ are among the last $q$ leaves $Q$. Hence
\[
 W_n-W_{n-q}=\sum_{e:D_e\subseteq Q}\ell(e).
\]
As $Q$ is uniform over the $q$-subsets of $R$, multiplying by $\binom{jd}q$ turns the conditional average into a sum. Expand the $j$th power. An ordered tuple $e_1,\ldots,e_j$ with $D=\bigcup_i D_{e_i}$ receives the multiplier
\[
 \sum_{D\subseteq Q\subseteq R}(-1)^{|R|-|Q|}=\mathbf1_{\{D=R\}}.
\]
To cover $jd$ leaves, the $j$ sets must be disjoint and each must have size $d$. Only the stems of the largest branches have $d$ descendant leaves. Each choice of $j$ such stems occurs in $j!$ orders with weight $\prod_{i\in I}t_i$. Finally, $R$ is uniform over the $\binom n{jd}$ possible sets and its complement is uniformly ordered. This proves~\eqref{eq:multi}.
\end{proof}

\subsection{Separating branches by their losses}\label{sec:loss}

Suppose $n\ge3d$ and the losses differ. Of the smallest and largest losses, we want one of lesser multiplicity. Deleting all branches with that loss leaves at least half the leaves.

\lead{Counting branches.}
For either extreme $b$, put $I_b=\{i:b_i=b\}$. Take $f=\mathbf1_{\{W_k=W_n-jb\}}$ in~\eqref{eq:multi}. The losses add since the remaining $k>d$ leaves span $o$. Their sum equals $jb$ only if every deleted branch has loss $b$. Thus the left side is
\[
 \sum_{\substack{I\subseteq I_b\\|I|=j}}\prod_{i\in I}t_i,
\]
which is positive exactly when $j\le|I_b|$.

For $n>3d$ test both extremes for $j=1,\ldots,J$, where $J=\lceil n/d\rceil-2$ is the largest integer with $n-jd>d$. The first zero gives the smaller multiplicity $j-1$. If neither test gives zero, then $2J\le m\le n/d\le J+2$. Since $J\ge2$, equality holds throughout. Thus $n=4d$ and both extremes occur twice.

When $n=3d$ we can test only $j=1$. Label the two extremes $b,b'$ so that $2b+b'\ne W_n$, which is possible since they differ. Then $b$ occurs once. Otherwise two branches with loss $b$ and one with loss $b'$ would exhaust the tree and give $W_n=2b+b'$.

We have now found an extreme $b$ of known multiplicity $s=|I_b|$ with $2sd\le n$. If $s=1$, Section~\ref{sec:high} applies.

\lead{Deleting the whole group and deleting one member.}
Suppose $s\ge2$. Let
\[
 H=G\prod_{i\notin I_b}P_i,\qquad
 R=\sum_{i\in I_b}t_i\!\!\prod_{\ell\in I_b\setminus\{i\}}P_\ell .
\]
Deleting the whole group leaves $H$. Deleting just one member and summing with the stem weights gives $HR$. Apply~\eqref{eq:multi} for $j=s$ and $j=1$, restricting to $W_k=W_n-jb$. Normalize only for $j=s$, when the deletion set is unique. Since $n-sd\ge sd>d$, we obtain the high coefficients of $H$ and $HR$ by~\eqref{eq:marginal}. We used one coordinate for deletion, one for the restriction and one for the marginal.

Now $\deg H=n-sd\ge sd=d+\deg R$ and $R(0,y)=\nu(\{b\})$. Lemma~\ref{lem:division} gives $R$. For two candidates, $\deg((H-H')R)\le d$. Since $\deg R\ge d$ and $H-H'$ has zero constant term, $H=H'$. We have found a factor of $F$ of degree at least $d$.

\subsection{Two distinguishable branches}\label{sec:two}

If $2d<n<3d$, the division in Section~\ref{sec:high} may stop too soon. There are then exactly two largest branches. Suppose $(b_1,t_1)\ne(b_2,t_2)$. For distinct losses, $\nu$ gives the stem lengths. For equal losses,~\eqref{eq:count} gives them and the intrinsic lengths differ. In either case we know both $V_i$ above degree $d$ by Section~\ref{sec:high}.

The smaller branches occur in both complements, so
\[
 V_1=GP_2,\qquad V_2=GP_1,\qquad V_1V_2=GF.
\]
We know this product above degree $n$, since a missing term affects only degrees up to $d+(n-d)$. As $d+\deg G=d+r\le n$ and $G(0,y)=1$, Lemma~\ref{lem:division} with $H=F$, $R=G$ gives $G$. Lemma~\ref{lem:root} recovers the smaller branches and hence $U_B$.

\lead{A weighted sum of the two branches.}
For $\{i,j\}=\{1,2\}$, a sample in $C_j=B\cup A_i$ either stays in one part or meets both. In the latter case it spans $o$. Therefore
\[
 U_{C_j}-U_B-U_{A_i}+1=(G-1)(P_i-1).
\]
If $b_1\ne b_2$, the final lengths distinguish the complements under $\D_dL_T$. We know both $U_{C_j}$ and, from $\D_{n-d}L_T$, the sum $\sum_i t_iU_{A_i}$. Use weights $w_i=t_i$.

If $b_1=b_2$, then $a_1\ne a_2$. We know both $U_{A_i}$ and the sum $\sum_j t_jU_{C_j}$. Use $w_1=t_2$ and $w_2=t_1$ since $C_j$ contains $A_i$ for $j\ne i$.

In either case, multiply by $w_i$, sum over $i$ and divide by $G-1\ne0$ to obtain $w_1P_1+w_2P_2$.

Compare two candidates, matching the branches by $(b_i,t_i)$. Since the weighted sums agree, $P_2-P'_2=-(w_1/w_2)(P_1-P'_1)$. Substitution gives
\[
 F-F'=G(P_1-P'_1)\bigl(P_2-(w_1/w_2)P'_1\bigr).
\]
Choosing all $d$ leaves in branch $i$ gives rooted length $b_i$. Thus the last factor has leading coefficient $y^{b_2}-(w_1/w_2)y^{b_1}\ne0$ in degree $d$. Either the exponents differ or the weights do. As $\deg G=r=n-2d>0$, any nonzero difference would contradict~\eqref{eq:degree}. Hence $F=F'$.

\subsection{When every largest branch gives the same loss}\label{sec:repeat}

Suppose all losses equal $b$. We know the multiplicity $m_v$ of each stem length $v$ by~\eqref{eq:count}, since $a_i=b-t_i$. If some $m_v=1$, Section~\ref{sec:high} applies for $n\ge3d$ and Section~\ref{sec:two} for $n<3d$. Thus we may assume $m_v\ge2$ for each of the $h$ distinct stem lengths, so $m\ge2h$.

\lead{Counting deletions.}
With two largest branches of equal stem length $t$, the three coefficients in
\[
 G(P_1+tz)(P_2+tz)=F+tG(P_1+P_2)z+t^2Gz^2
\]
correspond to deleting neither branch, one branch, or both. Choosing $P_i$ keeps branch $i$, while choosing $tz$ removes it with weight $t$.

In general put
\[
 B_v(z)=\prod_{i:t_i=v}(P_i+vz),\qquad
 H(z)=G\prod_v B_v(z),\qquad E(z)=\prod_i(1+t_i z).
\]
Here $v$ ranges over distinct stem lengths. The coefficient $[z^j]H$ sums the rooted polynomials after $j$ deletions with total weight $[z^j]E$. Our goal is $H(0)=F$.

\lead{What do we observe?}
We can count the same samples without requiring the root. Define
\[
 U_j=\sum_{|I|=j}\Bigl(\prod_{i\in I}t_i\Bigr)U_{C_I},
 \qquad T_v=\sum_{i:t_i=v}U_{A_i}.
\]
We know $T_v$ by keeping final length $b-v$ under $\D_{n-d}L_T$, applying~\eqref{eq:marginal} and dividing by $v$. We also know $U_j$ for $j<m$. Indeed, $U_0=U_T$ and~\eqref{eq:multi} gives the required marginals whenever $n-jd>d$. The sole exception is $r=0$, $j=m-1$. Then only one branch remains, and
\[
 U_{m-1}=\Bigl(\prod_i t_i\Bigr)\sum_v T_v/v.
\]

\lead{Which samples need a correction?}
A sample meeting two branches already spans $o$. If it lies entirely in the smaller branches, the correction for adding the root is $D=G-U_B$, regardless of which largest branches we remove. If it lies in $A_i$, the correction is $P_i-U_{A_i}$ and applies only when $A_i$ survives. To exclude deletions of $A_i$ we omit the factor $1+t_i z$ from $E(z)$. Grouping by stem length and writing $S_v=\sum_{i:t_i=v}P_i$ gives
\begin{equation}\label{eq:master}
 H(z)=\sum_{j=0}^m U_jz^j+E(z)D+\sum_v\frac{E(z)}{1+vz}(S_v-T_v).
\end{equation}
The empty sample needs no correction. Each $S_v-T_v$ therefore vanishes at $x=0$ and has degree at most $d$. We have the slightly stronger bound
\[
 D(0,y)=0,\qquad \deg_x D\le\min(r,d-1),
\]
since there are only $r$ leaves in $B$ and no smaller branch contains $d$ leaves.

\lead{One stem length.}
If $h=1$, moving the root in both directions across each stem of length $t$ gives one more observable quantity,
\begin{equation}\label{eq:common}
 tS_t+y^t[z]H .
\end{equation}
To see why this is known, orient all edges away from $o$. Each outward side has at most $d$ leaves and its opposite side has more than $d$. Thus $K=K_{\mathcal L,o}=\sum_{a\le d}\mathcal J_a$ by~\eqref{eq:telescope}. For the far endpoint $c_i$ of stem $i$, substitute $P_i-1=y^t(P_{A_i,c_i}-1)$ into~\eqref{eq:jump}. The two orientations give
\[
 \begin{aligned}
 y^t J_{A_i}&=(y^t-1)K_{A_i,o}+t(P_i-1),\\
 J_{C_i}&=(y^t-1)K_{C_i,o}+ty^t(V_i-1).
 \end{aligned}
\]
Since $K_{A_i,o}+K_{C_i,o}=K$ and $[z]H=t\sum_i V_i$, summing yields
\[
 tS_t+y^t[z]H=y^t\mathcal J_d+\mathcal J_{n-d}-m(y^t-1)K+mt(1+y^t).
\]
The right side is known by Lemma~\ref{lem:cut}.

\subsection{Why the correction is unique}\label{sec:comparison}

Compare two trees with the same $\mathcal M_3$. They have the same $b$, $m_v$ and $r$. We show that their factors $G$ and $B_v$ agree by comparing the product formula for $H$ with~\eqref{eq:master}.

At $y=1$ we count samples by size alone. Each leaf can either be chosen or omitted. Hence, writing $L=(1+x)^d$ and $g=(1+x)^r$, we have
\[
 P_i(x,1)=L,\qquad G(x,1)=g,\qquad B_v(z)|_{y=1}=(L+vz)^{m_v}.
\]
These expressions agree for both trees. Suppose some $G$ or $B_v$ differs. Expand in powers of $y-1$ and take the first order $k$ at which any factor differs. For any polynomial $A$ write $\delta A=[(y-1)^k](A-A')$, where primes refer to the second tree.

Since each factor difference is divisible by $(y-1)^k$, its multiplier can be evaluated at $y=1$. Subtracting the products one factor at a time gives
\begin{equation}\label{eq:linear}
 \delta H=(\delta G)\prod_v(L+vz)^{m_v}
 +g\sum_v(\delta B_v)\prod_{w\ne v}(L+wz)^{m_w}.
\end{equation}
Agreement through order $k-1$ also holds for $S_v$ and $D$, because
\[
 S_v=v^{1-m_v}[z^{m_v-1}]B_v,\qquad
 D=H(0)-U_T-\sum_v(S_v-T_v).
\]

\lead{The first $h$ coefficients.}
We claim that
\begin{equation}\label{eq:zero}
 [z^j]\delta H=0,\qquad 0\le j<h.
\end{equation}
For $h\ge2$, each term of~\eqref{eq:linear} contains at least $2(h-1)\ge h$ factors of the form $L+wz$. Indeed, even if one group changes, every other group contains at least two branches. To obtain $z^j$ for $j<h$, at least one of these factors must contribute $L$. Thus $[z^j]\delta H$ is divisible by $(1+x)^d$. On the other hand, $U_j$ agrees for the two trees, so~\eqref{eq:master} says the difference has degree at most $d$ and vanishes at $x=0$. It must be zero.

For $h=1$ we need only $\delta H(0)=0$. There is no second group of stems, so we use the two orientations of each stem instead. From~\eqref{eq:master},
\[
 \delta H(0)=\delta D+\delta S_t,\qquad
 [z]\delta H=mt\,\delta D+(m-1)t\,\delta S_t.
\]
Applying $\delta$ to~\eqref{eq:common} gives
\[
 0=t\,\delta S_t+[z]\delta H=mt\,\delta H(0).
\]

\lead{Separating the stem lengths.}
Let $M(z)=\prod_v(1+vz)$, using each distinct length once. Since the $U_j$ agree for $j<m$, equation~\eqref{eq:master} gives
\begin{equation}\label{eq:rat}
 \delta H\equiv\frac{E(z)}{M(z)}
 \underbrace{\left(\delta D\,M(z)+\sum_v\delta S_v\frac{M(z)}{1+vz}\right)}_{C(z)}
 \pmod{z^m}.
\end{equation}
Working modulo $z^m$ avoids the unknown $U_m$. Since $E/M$ has constant term one,~\eqref{eq:zero} forces the first $h$ coefficients of $C$ to vanish. But $\deg_z C\le h$, and only $\delta D\,M$ contributes to $z^h$. Hence, as $h<m$,
\[
 C(z)=z^h\Bigl(\prod_v v\Bigr)\delta D,\qquad
 [z^h]\delta H=\Bigl(\prod_v v\Bigr)\delta D.
\]
Read the same coefficient in~\eqref{eq:linear}. The first term contributes a multiple of $L$ since $h<m$, and the others are multiples of $g$. Thus $(1+x)^{\min(r,d)}$ divides $\delta D$. Since $\deg_x\delta D\le\min(r,d-1)$ and $\delta D(0)=0$, we have $\delta D=0$.

Now $C=0$. At $z=-1/v$ only $\delta S_v\prod_{w\ne v}(1-w/v)$ remains, so every $\delta S_v$ vanishes.

\lead{Recovering the factors.}
Equation~\eqref{eq:rat} now gives $[z^j]\delta H=0$ for $j<m$. In particular, consider deleting all but one largest branch. The smaller branches remain in every choice, so
\[
 [z^{m-1}]H=\Bigl(\prod_i t_i\Bigr)G\sum_v S_v/v.
\]
Taking the difference at order $k$ gives
\[
 0=\Bigl(\prod_i t_i\Bigr)(\delta G)L\sum_v m_v/v.
\]
Hence $\delta G=0$. Since $[z^m]H=(\prod_i t_i)G$, the last coefficient also agrees and $\delta H=0$.

Finally, fix $v$. In~\eqref{eq:linear}, cancel $g$ and reduce modulo $(L+vz)^{m_v}$ in $\mathbb Q(x)[z]$. Only the term containing $\delta B_v$ remains. All factors $L+wz$ with $w\ne v$ are coprime to $L+vz$, so $(L+vz)^{m_v}$ divides $\delta B_v$. Yet $\deg_z\delta B_v<m_v$, since both candidates have leading coefficient $v^{m_v}$. Thus every $\delta B_v$ vanishes, contradicting our choice of $k$.

We have recovered $F=H(0)$. Lemma~\ref{lem:root} now determines the tree rooted at $o$. Since the rooted tree determines the underlying unrooted
tree, this proves the theorem for positive integer edge
lengths. The reduction in Section~\ref{sec:real} extends
the result to arbitrary positive real edge lengths.
\hfill$\square$

\section{Conclusion}

Evans and Lanoue~\cite{evans2018recovering} asked whether a tree can be recovered from the joint distribution of the lengths of subtrees spanned by leaves sampled uniformly without replacement. We have shown that even the three-dimensional marginals of this distribution suffice. 

Our proof illustrates how much geometric information is contained in the distribution of subtree lengths. Although we never observe the distance between two sampled subtrees directly, the inclusion--exclusion principle allows us to recover it in expectation. We then exploit a fundamental property of rooted trees: once a root is fixed, the length of the subtree connecting the sampled leaves to the root is the sum of the lengths contributed by each branch. This additive structure translates into a product of generating polynomials, whose factorization
allows us to recover the individual branches.

\section*{Acknowledgments}
\small
I thank Prof. Steven N.~Evans for introducing me to this problem when I was an undergraduate student at UC Berkeley. I thank Harry Wang, a fellow undergraduate at UC Berkeley and now a PhD student at Cornell University, for suggesting the idea of encoding paths in a tree using polynomials during his Christmas visit to my place in 2026.

I had hoped to spend more time polishing this paper, but the (unexpected) growing interest in the earlier version prompted me to share the proof, which was completed on December 25, 2026.

\bibliographystyle{plain}
\bibliography{references}
\newpage
\appendix
\titleformat{\section}{\large\bfseries}{Appendix \thesection.}{.55em}{}
\renewcommand{\thesection}{\Alph{section}}
\numberwithin{equation}{section}

\section{The fixed-core conjecture}\label{app:core}

\begin{corollary}[Conjecture 4.4 of the first version, strengthened]\label{cor:core}
Let $K$ be a tree with at least two vertices. Attach $c(v)$ new leaves to each vertex $v$, where $c(v)$ is a nonnegative integer, positive at every leaf of $K$. Give every edge length one and denote the resulting tree by $T_c$. Then
\[
 \mathcal M_3(T_c)=\mathcal M_3(T_{c'})
 \quad\Longleftrightarrow\quad
 c'=c\circ\varphi\quad\text{for some }\varphi\in\operatorname{Aut}(K).
\]
\end{corollary}
\begin{proof}
Such an automorphism extends to an isomorphism of the enlarged trees. Conversely, suppress vertices of degree two and apply Theorem~\ref{thm:main}. Expanding each edge of length $j$ into $j$ unit edges restores the original trees and extends the isomorphism. Removing all leaves in one step removes exactly the added leaves. The remaining isomorphism is an automorphism of $K$ matching the attachment counts.
\end{proof}

\section{How much of the random length sequence is needed?}\label{sec:limits}

\subsection{One-dimensional marginals}\label{app:example}
Attach leaves to five successive vertices of a path in the numbers
\[
 C_1:(2,3,2,5,3),\qquad C_2:(2,5,3,2,3),
\]
and give all edges length one. These lists are adapted from Eisenstat and Gordon~\cite[Theorem~2.6]{eisenstat2006non}. They are neither equal nor reversals, so the trees are nonisomorphic.

For $k\ge2$, $W_k=k+h$, where $h$ is the distance along the path between the extreme attachment sites sampled. To count samples of width at most $h$, slide a window of $h+1$ sites along the path. Add $\binom uk$ for each window containing $u$ leaves and subtract the analogous counts for consecutive overlaps. A sample fitting in $j$ windows fits in exactly $j-1$ such overlaps.

\begin{center}
\small
\begin{tabular}{@{}c cc cc@{}}
\toprule
&\multicolumn{2}{c}{Leaves per window}&\multicolumn{2}{c}{Leaves per overlap}\\
\cmidrule(lr){2-3}\cmidrule(lr){4-5}
$h$ & $C_1$ & $C_2$ & $C_1$ & $C_2$\\
\midrule
1 & $5,5,7,8$ & $7,8,5,5$ & $3,2,5$ & $5,3,2$\\
2 & $7,10,10$ & $10,10,8$ & $5,7$ & $8,5$\\
3 & $12,13$ & $12,13$ & $10$ & $10$\\
\bottomrule
\end{tabular}
\end{center}
Only $h=2$ requires cancellation. Both counts reduce to $2\binom{10}k-\binom5k$. For $h=0$ the individual counts agree up to order, and for $h=4$ all samples fit. Thus each $W_k$ has the same law in both trees.

The joint laws differ. For $W_2=4$ and $W_3=7$, the first two leaves must be attached to the middle site and one end, in either order, and the third to the opposite end. The middle site carries two leaves in $C_1$ and three in $C_2$, while the end counts agree.

\subsection{A single length sequence}
Evans and Lanoue~\cite[Question~10.2]{evans2018recovering} asked which length sequences are possible. For positive real edge lengths the condition is exactly $0<w_2<\cdots<w_n$. Each new leaf adds at least its pendant edge. Conversely, take a star with successive arm lengths $w_2/2,w_2/2,w_3-w_2,\ldots,w_n-w_{n-1}$, or a single edge of length $w_2$ if $n=2$.

\subsection{The mean curve}\label{sec:mean}
The following answers the question about means in Evans and Lanoue~\cite[Question~10.3]{evans2018recovering}.

\begin{proposition}\label{prop:mean}
A vector $(m_2,\ldots,m_n)$ is a possible mean curve if and only if
\begin{equation}\label{eq:means}
 m_k=\sum_{a=1}^{\lfloor n/2\rfloor}c_a
 \left(1-\frac{\binom ak+\binom{n-a}k}{\binom nk}\right),
 \qquad 2\le k\le n,
\end{equation}
with $c_1>0$ and $c_a\ge0$ for $a\ge2$. The coefficients are unique.
\end{proposition}
\begin{proof}
Let $c_a$ be the total length of edges of split size $a$. An edge is absent exactly when all sampled leaves lie on one side, giving the rarefaction formula~\eqref{eq:means} \cite{nipperess2013mean}. For $n\ge3$, the means determine the mass in~\eqref{eq:deletion} by~\eqref{eq:average}. This mass is $c_a$ for $2a<n$ and $2c_a$ for $2a=n$.

Conversely, take a binary caterpillar with $n\ge3$ leaves and pendant lengths $c_1/n$. For each $a\ge2$ with $c_a>0$, retain one internal edge of split size $a$ and give it length $c_a$. Contract the other internal edges. This realizes the prescribed totals. For $n=2$, $m_2=c_1$ is the length of the only edge.
\end{proof}

\subsection{The first few draws}\label{sec:short}
Theorem~\ref{thm:main} allows observations anywhere in the sequence. For initial segments we adapt the four-subtree construction of Clifton et al.~\cite{clifton2025decks}.

\begin{proposition}\label{prop:prefix}
For every $n\ge25$, two nonisomorphic unit-edge trees with $n$ leaves and all internal degrees three have the same law of $(W_2,\ldots,W_k)$ for some $k\ge\max\{3,\sqrt{n/6}-1\}$.
\end{proposition}
\begin{proof}
Write $[A,B]$ for the rooted tree joining the roots of $A,B$ to a new root by unit edges. Track both rooted and unrooted lengths after each draw. Start with two rooted binary trees on six leaves. One joins a two-leaf tree to a balanced four-leaf tree, the other joins two three-leaf trees. Both have two leaves at depth two and four at depth three, so the first pair of lengths has the same law.

Replace $(A,B)$ recursively by
\[
 \big([[A,A],[B,B]],\ [[A,B],[A,B]]\big).
\]
The root branches distinguish the two trees. Agreement in law through $k$ draws extends to $2k+1$ draws. Indeed, randomly permute the four positions by a uniform symmetry of the balanced four-leaf tree. The sequence of positions sampled is independent of this symmetry since the blocks have equal size. Given the positions, at most one block receives more than $k$ draws. By symmetry this block is equally likely to be $A$ or $B$ in either construction. All other blocks have the same joint law of lengths by induction, and the orders within blocks are independent.

These lengths determine both global lengths. For the rooted span, connect occupied blocks to the root. For the unrooted span, use the local unrooted length if only one block is occupied. Otherwise add the local rooted lengths and the length connecting the occupied block roots.

After $j$ steps there are $s=6\cdot4^j$ leaves and agreement through $k=2^{j+1}-1$ draws. Choose $s<n\le4s$. Then $j\ge1$ and $k+1=\sqrt{4s/6}\ge\sqrt{n/6}$. Attach the same rooted binary caterpillar on $n-s$ leaves to each root by a unit edge, allowing a single leaf. Conditioning on which draws come from this branch preserves agreement.

The old root is the unique vertex whose removal gives two components of $s/2$ leaves each. Elsewhere in the old tree both child subtrees are smaller. At each internal vertex of the added caterpillar one component has at least $s$ leaves and another has one. Cancelling the common branch at the old root proves nonisomorphism.
\end{proof}

\subsection{Recovering the marginals from independent samples}\label{app:sample}
Observe $N$ independent random length sequences with exact lengths. Put $p=\min(3,n-1)$. Cutting a uniform order at $p$ fixed indices gives blocks of sizes $b_1,\ldots,b_{p+1}$. The selected lengths depend only on block membership. Thus each atom probability $p_s$ is a multiple of $1/D$, where $D=n!/\prod_i b_i!\le(p+1)^n$.

Rounding the empirical frequencies $\widehat p_s$ to this grid fails only if some error is at least $1/(2D)$. Since
\[
 \E\sum_s(\widehat p_s-p_s)^2=\frac{1-\sum_s p_s^2}{N}\le\frac1N,
\]
Markov's inequality and a union bound over the index sets bound the probability of failing to recover $\mathcal M_3(T)$ by $4\binom{n-1}p(p+1)^{2n}/N$. Smaller marginals follow by projection.

\section{Random trees}\label{sec:random}
Suppose we draw a fresh tree before each uniform ordering. Evans and Lanoue~\cite[Theorem~1.12]{evans2018recovering} proved identifiability within certain regular unit-edge families. In general the law of the tree is not identifiable, even with three leaves. Choose the arm lengths of a tripod from a uniform row or a uniform column of
\[
 \begin{pmatrix}8&1&6\\3&5&7\\4&9&2\end{pmatrix}.
\]
The two distributions have disjoint supports. In both cases $W_3=15$ and $W_2=15-U$, where the omitted arm length $U$ is uniform on $\{1,\ldots,9\}$. Subdividing the arms into unit edges gives the same example for combinatorial trees.

A tree is \emph{ultrametric} if some point is equidistant from all leaves. We use the Borel structure on the positive edge lengths of each reduced shape modulo its finite symmetry group.

\begin{proposition}\label{prop:mix}
For a random reduced tree with $n$ leaves and positive edge lengths, the law of the random length sequence determines whether the tree is almost surely ultrametric. If so, it determines the distribution of the tree.
\end{proposition}
\begin{proof}
The case $n=2$ is immediate. For $n\ge3$, set $D=W_2/W_3-2/3$. Given the tree and the unordered first triple, $D$ is uniform over three values $d_i$ counted with multiplicity. They sum to zero since each edge of the span occurs in two pairwise distances. Hence
\[
 \sum_i(d_i^-)^2\le\Big(\sum_i d_i^-\Big)^2
 =\Big(\sum_i d_i^+\Big)^2\le2\sum_i(d_i^+)^2.
\]
At most two terms are positive. Equality holds throughout exactly when the maximum occurs at least twice. Thus $\E D_-^2=2\E D_+^2$ precisely when almost surely every triple has two equal largest distances.

This is equivalent to ultrametricity. Indeed, for a diameter $uv$ of length $2R$ with midpoint $o$, every other leaf $x$ satisfies
\[
 R+d_T(x,o)=\max\{d_T(x,u),d_T(x,v)\}=2R.
\]
Conversely, if all leaves are equidistant from $o$, the two largest distances in every triple coincide.

Root the tree at $o$ and measure height from the leaves. Let $s_j$ be the height where leaf $j$ first joins the preceding rooted span and $H_j$ the height of the most recent common ancestor of the first $j$ leaves. With $H_1=0$,
\[
 H_j=\max(H_{j-1},s_j),\qquad X_j=s_j+(s_j-H_{j-1})_+.
\]
The rooted span grows by $s_j$ and the path from the root to the unrooted span shortens by $H_j-H_{j-1}$. The second formula is strictly increasing in $s_j$, so the sequence determines every $s_j$.

An internal vertex with $b$ children contributes its height $b-1$ times, once for each child visited after the first. The resulting multiset is independent of the ordering. Given it, only finitely many shapes and height assignments are possible, and height differences give the edge lengths.

Distinct candidates have distinct lexicographically least length sequences~\cite[Remark~1.7]{evans2018recovering}. Indeed, the recursion preserves lexicographic order. A least ordering exhausts each child subtree before entering another, since a draw within the current subtree joins at a lower height. Splitting the least sequence of heights at each occurrence of its maximum gives the least sequences of the child subtrees. Empty blocks represent leaves. Recursion recovers the tree.

Condition on the multiset, which depends only on the tree and hence preserves uniform sampling given the tree. Order the candidates by their least sequences. Only the first tree can produce the smallest sequence. Dividing its observed probability by its probability under that tree gives the first mixing weight. Subtract that contribution and repeat. Sorting the heights and testing finitely many assignments lists the candidates measurably, so the conditional weights determine the mixing law.
\end{proof}

\end{document}